\documentclass{amsart}
\usepackage[utf8]{inputenc}
\usepackage{amsmath, amsthm, amssymb, amsfonts}
\usepackage{bm}
\usepackage{dsfont, comment}
\usepackage[utf8]{inputenc}
\usepackage{rotate}
\usepackage{enumitem}
\usepackage{tikz}
\usepackage{tikz-cd}
\usepackage[arrow,matrix,curve]{xy} 	
\usepackage{soul}

\usepackage{xcolor}
\usepackage{todonotes}
\usepackage{alltt} 
\usepackage{amsmath,amssymb}
\usepackage{url}
\usepackage{todonotes}
\usepackage[margin=1in]{geometry}
\usepackage{framed}

\theoremstyle{plain}
\newtheorem{theorem}{Theorem}[section]

\newtheorem{lemma}[theorem]{Lemma}

\newtheorem{corollary}[theorem]{Corollary}

\theoremstyle{definition}

\newtheorem{remark}[theorem]{Remark}

\newcommand{\norm}[1]{\left\lVert#1\right\rVert}

\definecolor{darkpastelgreen}{rgb}{0.01, 0.75, 0.24}

\newcommand{\mathseq}[2]{\left(#1\right)_{#2}}
\newcommand{\Exp}[1]{\mathbb{E}\left(#1\right)}

\newcommand{\Prob}[1]{\mathbb{P}\left(#1\right)}

\newcommand{\N}{\mathbb{N}}
\newcommand{\Z}{\mathbb{Z}}
\newcommand{\R}{\mathbb{R}}

\DeclareMathOperator{\var}{Var}

\DeclareMathOperator{\Cov}{Cov}

\definecolor{mucolor}{rgb}{0.85, 0.40, 0.0}

\title{Multi-Dimensional Dependent Random Variables and Poissonian pair correlation}
\date{\today}

\author{Michael Gnewuch \and Mario Ullrich \and Christian Weiß \and Marcin Wnuk}

\email{}
\begin{document}

\begin{abstract} We construct two classes of random sequences generically having  multi-dimensional Poissonian pair correlation (PPC). The first class are mixed sequences consisting of arbitrary low-discrepancy sequences and at least one coordinate containing a random sequence drawn independently from uniform distribution. As a second class we consider a wide class of random walks on the multi-dimensional torus. In particular, this covers random walks whose increments have an arbitrary Lebesgue density, which was previously known only for $d=1$ and densities in $L^p$ for $p>1$.
\end{abstract}

\maketitle

\section{Introduction and statement of results}\label{sec:intro}

Because of their pervasiveness in many different fields of mathematics as well as their importance for practical applications, the study of equidistributed sequences has a long-standing tradition. One important generic property of a random sequence drawn independently from uniform distribution on the unit interval is that it has so-called Poissonian pair correlation (PPC), see e.g. \cite{Mar07}. A complementary result states that a deterministic sequence having Poissonian pair correlation is necessarily uniformly distributed, see \cite{aistleitner:pair_corr_equi}. The concept of PPC was popularized in \cite{RS98} and has attracted lots of attention since, including several generalizations to other domains, cf. \cite{Mar20, Wei23}. In this article, we are interested in the multi-dimensional version of PPC. Denote by $\mathbb{T}^d$ the $d$-dimensional torus, i.e. the set $[0,1)^d$ with all the arithmetic operations taken coordinatewise modulo 1. As defined in \cite{HKL19}, a sequence $(x_n)_{n \geq 1}$ in $\mathbb{T}^d$ has Poissonian pair correlation if for all $s\geq 0$ it holds that
\[
\lim_{N \to \infty} R_N^{(d)}(s) := \lim_{N \to \infty} \frac{1}{N} \# \left\{ 1 \leq k \neq l \leq N \, : \, \norm{x_k-x_l}_\infty \leq \frac{s}{N^{1/d}} \right\} = (2s)^d,
\]
where for $x = (x^{(1)}, \ldots, x^{(d)}) \in \mathbb{T}^d$ we write
\[
\norm{x}_\infty := \max \left( \norm{x^{(1)}},\ldots,\norm{x^{(d)}}\right)
\]
and $\norm{\cdot}$ denotes the distance to the nearest integer. 
Also in the multi-dimensional setting, PPC is a generic property of \emph{independent} random variables drawn from uniform distribution, see \cite[Theorem 1]{HKL19}. Only few other examples of random sequences with multi-dimensional Poissonian pair correlation are known, compare \cite{SCHMIEDT2024422}. 

The purpose of the present paper is to construct several new classes of random sequences generically having Poissonian pair correlation. Our first contribution is the following: It was shown in \cite[Theorem~3]{HKL19} that multi-dimensional Kronecker sequences cannot possess Poissonian pair correlation. However, it was left open what happens for coordinate-wise combinations of Kronecker sequences and random sequences; such a combined sequence is also called a mixed sequence.
We answer this question in a more general context by considering combinations of arbitrary low-discrepancy sequences and at least one coordinate containing a random sequence drawn  independently from uniform distribution. As a first result we provide a sufficient condition for a mixed sequence to have Poissonian pair correlation, which will be derived from the following more general theorem.

\begin{theorem} \label{thm:mixed} Let $d=m+k$ with $m\geq 0$ and $k\geq 1$.
Let $(x_n)_{n\geq 1}$ be a deterministic sequence in $[0,1)^m$, and let $(Y_n)_{n\geq 1}$ be i.i.d. random variables drawn from the uniform distribution on $[0,1)^k$. Define  the $\mathbb{T}^d$-valued random variables $Z_n$ for $ n \in \mathbb{N}$ via
\[
Z_n:=(x_n,Y_n).
\]
Assume that, for every fixed $s>0$, the deterministic quantity
\[
K_N^{(m)}(s) := \#\left\{ 1\leq i\neq j\leq N: \norm{x_i-x_j}_\infty\leq \frac{s}{N^{1/d}}
\right\}, \qquad N \in \mathbb{N},
\]
satisfies
\begin{equation} \label{eq:KNms}
K_N^{(m)}(s) = N^2\left(\frac{2s}{N^{1/d}}\right)^m + o\left(N^2N^{-m/d} \right),\qquad N \in \mathbb{N}.
\end{equation}
Then, for every $s\geq 0$, we have 
\[
\lim_{N \rightarrow \infty} R_N^{(d)}(s) =  (2s)^d \quad \text{ almost surely.}
\]
\end{theorem}

As already pointed out, Theorem~\ref{thm:mixed} can be applied for example to low-discrepancy sequences, i.e., sequences $(x_n)_{n \geq 1}$ in $[0,1)^d$ with $D_N((x_n)_{n \geq 1}) = O(\log(N)^d/N)$, where the extreme discrepancy $D_N$ is defined as 
\[
D_N((x_n)_{n \geq 1}) := \sup_{B \subset [0,1)^d} \left| \frac{\# \left\{ 1 \leq n \leq N \, : \, x_n \in B \right\}}{N} - \lambda_d(B) \right|
\]
with the supremum taken over all $d$-dimensional intervals $B = [a_1,b_1) \times \ldots \times [a_d,b_d)$ with $0 \leq a_i < b_i \leq 1$ for $i=1,\ldots,d$ and $\lambda_d(\cdot)$ denotes the $d$-dimensional Lebesgue measure, see e.g. \cite{KN74} for details. In this way we obtain:

\begin{corollary} \label{cor:low-discrepancy}
Let $d=m+k$ with $0\leq m\leq d-1$. Let $(x_n)_{n\geq 1}$ be a deterministic sequence in $[0,1)^m$ such that the extreme discrepancy satisfies
\begin{equation} \label{eq:discrepancy}
D_N((x_n)_{n \geq 1}) = O\left(\frac{\log(N)^m}{N}\right), \quad N \in \mathbb{N}.
\end{equation}
Let $(Y_n)_{n\geq 1}$ be i.i.d. random variables drawn from uniform distribution on $[0,1)^k$ and define the random variables $Z_n:=(x_n,Y_n)$ with values in $\mathbb{T}^d$. Then $(Z_n)_{n\geq 1}$ has almost surely $d$-dimensional Poissonian pair correlation.
\end{corollary}

The corollary is reminiscent of \cite[Theorem~1.2]{SCHMIEDT2024422}, where it has been proved that small additive stochastic jittering suffices to turn a multi-dimensional low-discrepancy sequence into one with Poissonian pair correlation. In some sense, Theorem~\ref{thm:mixed} is close to the classical results on Poissonian pair correlation for uniformly distributed random sequences, because it assumes independence of the random variables in at least one dimension. A related question is whether and under which conditions dependent random sequences exhibit Poissonian pair correlation. This was studied systematically in \cite{FGW25}, where the pair correlation function $R_N^{(1)}(s)$ of sequences of one-dimensional \emph{dependent} random variables was analyzed. In particular, it was shown that the one-dimensional random walk on the $1$-dimensional torus has Poissonian pair correlation if the increments have a Lebesgue density in $L^p$ for some $p > 1$; see \cite[Theorem~1.1]{FGW25}. More recently, Poissonian pair correlation was established in \cite{TZZ26} for increments with a discrete distribution supported on two values satisfying a certain Diophantine condition. The second aim of this paper is to generalize the result of \cite{FGW25} in two directions: we allow for an arbitrary dimension $d \in \mathbb{N}$ of the underlying domain and consider a broader class of increment distributions: Theorem~\ref{thm:randomwalk} does not require a Lebesgue density at all, and Corollary~\ref{cor:RWDensity} shows that every Lebesgue density suffices. 

For the next theorem, given two probability measures $\mu,\nu$ on $\mathbb{T}^d$ and $h \in \mathbb{N}$ we denote by $\mu^{*h}$ the $h$-fold convolution of $\mu$ and by $\lVert \mu - \nu  \rVert_{TV}$ the total variation distance between $\mu$ and $\nu$, i.e.
\begin{equation*}
\norm{\mu - \nu }_{TV} := \sup_{A : A  \text{ measurable }} |\mu(A)-\nu(A)|.
\end{equation*}
\begin{theorem} \label{thm:randomwalk} Let $(Y_n)_{n \geq 1}$ be i.i.d. $\mathbb{T}^d$-valued random variables with distribution $\mu$. 
Suppose that
\begin{enumerate}
\item For any $h \geq 1$ one has $\mu^{*h}(\{0\}) = 0,$
\item  there exist $C > 0$ and $\omega \in (0,1)$ such that for each $h \geq 1$ one has
\begin{equation*}\label{eq:TVConv}
        \norm{\mu^{*h} - \lambda_d}_{\textrm{TV}} \le C\omega^h.
\end{equation*}
\end{enumerate}
Define the random walk $(X_n)_{n \geq 1}$ in the following way: $X_1$ can have any distribution on $\mathbb{T}^d$ and 
\begin{equation*}
X_{n+1} :=\{X_n+Y_n\},  \quad n \geq 1,
\end{equation*}
where $\{\cdot\}$ denotes the component-wise fractional part of a vector. Then $(X_n)_{n \geq 1}$ almost surely has Poissonian pair correlation.
\end{theorem}
We would like to specify the above theorem to random walks whose increments have Lebesgue densities. To do so, we use the $d$-dimensional generalization of Schatte's Theorem from \cite{schatte:asym_distr_sum}.
\begin{theorem}[Multidimensional Schatte's Theorem]\label{thm:schatte_multidimensional}
    Let $Y$ be a random variable on $[0,1)^d$, and let $Y_1,Y_2, \ldots$ be independent copies of $Y$. Let $\mathseq{c_r}{r\in\Z^d}$ be the Fourier coefficients of $Y$ defined by 
    \[
      c_r = \int_{[0,1)^d} e^{2\pi i \langle r,x \rangle} \mathrm{d}\mu(x),
    \]
    where $\mu$ is the distribution of $Y$. Then the following statements hold:
    \begin{enumerate}
        \item[(i)] If $Y$ has an integrable Lebesgue density, then 
        \[\sup_{r \in \Z^d \setminus \{0\}}\vert c_r\vert<1,\]
        \item[(ii)] If $\sup_{r \in \Z^d \setminus \{0\}}\vert c_r\vert<1$, then there exist constants $C\geq 0$ and $\omega<1$ such that for all $n\in \N$ we have
        \[
            \sup_{x \in[0,1)^d}\vert G_n(x)- \prod_{i=1}^d x_i \vert\leq C\omega^n,
        \]  
        where
        \[
            G_{n} (x) = \Prob{\left\{ Y_1 + \ldots +Y_n \right\} \leq x}
        \]
        and the inequality $\{Y_1+\cdots+Y_n\}\leq x$ is understood component-wise as well.
        \end{enumerate}
\end{theorem}
The combination of Theorems~\ref{thm:randomwalk} and \ref{thm:schatte_multidimensional} allows us to show that any random walk with increments absolutely continuous with respect to Lebesgue measure has Poissonian pair correlation. In fact, only $(i)$ of Theorem \ref{thm:schatte_multidimensional} is required at this point. However, due to its independent interest, we include both parts of the generalization of \cite{schatte:asym_distr_sum}. Furthermore, a generalization of Theorem~\ref{thm:schatte_multidimensional}(i) can be found in Remark~\ref{Rem:GenSchatte}.
\begin{corollary}\label{cor:RWDensity}
    Let $(Y_n)_{n \geq 1}$ be i.i.d. $\mathbb{T}^d$-valued random variables distributed according to the Lebesgue density $f$. 
Define the random walk $(X_n)_{n \geq 1}$ in the following way: $X_1$ can have any distribution on $\mathbb{T}^d$ and 
\begin{equation*}
X_{n+1} := \{X_n+Y_n\} \quad n \geq 1.
\end{equation*}
Then $(X_n)_{n \geq 1}$ almost surely has Poissonian pair correlation.
\end{corollary}
This paper is organized as follows: In Section~\ref{sec:mixed} we prove Theorem~\ref{thm:mixed} and thereby provide a tool for analyzing the pair correlation of sequences consisting of deterministic and stochastic vector components. Afterwards we analyze the long-term behavior of the multi-dimensional random walk as described by our multi-dimensional version of Schatte's Theorem in Section~\ref{sec:Schatte}. This will allow us in Section \ref{sec:PPCRW} to prove its Poissonian pair correlation property.

\section{Mixed sequences} \label{sec:mixed}

Mixed sequences were introduced by Spanier in \cite{Spa95} to tackle
problems in particle transport theory. He suggested to use a hybrid-Monte Carlo sequence resulting from concatenating a deterministic low-discrepancy sequence with a Monte Carlo sequence, i.e., a sequence consisting of independent, uniformly distributed  points. This concatenating procedure is also known in the literature as \textit{padding by Monte Carlo}. Hybrid-Monte Carlo sequences showed a favorable performance in several numerical experiments, see, e.g., \cite{Okt96, OTB06}. Those papers also provided theoretical results on probabilistic discrepancy estimates of hybrid-Monte Carlo sequences which have been improved in \cite{Gne09, AH12}. Negative dependence properties and discrepancy estimates of mixed sequences resulting from the concatenation of two independent random sequences were studied in \cite[Sect.~3.4.5]{WGH20}. Favorable discrepancy bounds for padding Latin hypercube sampling (LHS) by Monte Carlo were provided in \cite{GH21}. Padding a sequence by LHS (instead of by Monte Carlo) was considered earlier by Owen \cite[Example~5]{Owe94}.

The main aim of this section is to prove Theorem~\ref{thm:mixed}. 
We use Lemma \ref{lem:PPCCriterion}, the proof of which relies on Chebyshev's inequality and the Borel-Cantelli lemma and can be found implicitly e.g. in \cite[Theorem~1]{HKL19}. 
\begin{lemma}\label{lem:PPCCriterion} \label{lem:as_convergence} Let $(X_n)_{n \geq 1}$ be a sequence of random variables in $[0,1)^d$ with 
\[
\lim_{N \to \infty} \Exp{R^{(d)}_N(s)} = (2s)^d
\]
and
\[
\var(R^{(d)}_N(s))=O_s(N^{-\gamma}), \qquad N \in \mathbb{N},
\]
for some $\gamma >0$ and all $s \geq 0$. Then $(X_n)_{n \geq 1}$ has almost surely Poissonian pair correlation.
\end{lemma}

The proof of Theorem \ref{thm:mixed}  relies on exploiting the fact that the $d$-dimensional process can be decomposed into a deterministic and a stochastic part which simplifies the calculation of the expectation and the variance. The condition on the deterministic quantity $K_N^{(m)}(s)$ is tailored so that it allows for a sufficiently fast convergence of the variance.

\begin{proof}[Proof of Theorem~\ref{thm:mixed}]
Let first $s = 0$. In this case the statistics $R_N^{(d)}(s)$ counts pairs of distinct points from $\{Z_1(\omega), \ldots, Z_N(\omega)\}$ which are exactly the same.\footnote{Formally, $R_N^{(d)}(s)$ is a ($\omega$-dependent) random variable here. Nonetheless, its dependence on $\omega$ is commonly swept under the rug in the literature and we therefore use that convention here as well.} However, as the last $k$ coordinates of $Z_n$ are i.i.d. uniformly distributed on $[0,1)^k$, we get $\mathbb{P}(R_N^{(d)}(s) = 0) = 1$. 
Let us now fix $s>0$ and set $a_N:=\frac{s}{N^{1/d}}$. It then follows that
\[
R_N^{(d)}(s) = \frac{1}{N} \sum_{\substack{1\leq i,j\leq N\\ i\neq j}} B_{ij}^{(N)}C_{ij}^{(N)},
\]
where
\[
B_{ij}^{(N)} := \mathds{1}_{\{\norm{x_i-x_j}_\infty\leq a_N\}},
\]
and
\[
C_{ij}^{(N)} := \mathds{1}_{\{\norm{Y_i-Y_j}_\infty\leq a_N\}}.
\]
For $N$ sufficiently large we have $a_N\leq 1/2$. For each fixed pair $i\neq j$, the difference $Y_i-Y_j$ modulo $1$ is uniformly distributed on $[0,1)^k$. Hence,
\[
\mathbb{E}(C_{ij}^{(N)}) = \mathbb P\left(\norm{Y_i-Y_j}_\infty\leq a_N\right) = (2a_N)^k.
\]
We first compute the expectation. Since $B_{ij}^{(N)}$ are deterministic,
\[
\Exp{R_N^{(d)}(s)} = \frac{1}{N} \sum_{\substack{1\leq i,j\leq N\\ i\neq j}}
B_{ij}^{(N)} \Exp{C_{ij}^{(N)}}.
\]
Thus,
\[
\Exp{R_N^{(d)}(s)} = \frac{1}{N} K_N^{(m)}(s)(2a_N)^k.
\]
Using the assumption \eqref{eq:KNms}, we get
\[
\Exp{R_N^{(d)}(s)} = \frac{1}{N} \left[ N^2\left(\frac{2s}{N^{1/d}}\right)^m + o\left(N^2N^{-m/d}\right) \right] \left(\frac{2s}{N^{1/d}}\right)^k.
\]
Since $d=m+k$, this yields
\[
\Exp{R_N^{(d)}(s)} = (2s)^d+o(1).
\]
We now estimate the variance. Since the quantities $B_{ij}^{(N)}$ are deterministic,
\[
\textrm{Var}\left(R_N^{(d)}(s)\right) = \frac{1}{N^2} \sum_{\substack{1\leq i,j\leq N\\ i\neq j}} \sum_{\substack{1\leq \ell,r\leq N\\ \ell\neq r}} B_{ij}^{(N)}B_{\ell r}^{(N)}
\textrm{Cov} \left( C_{ij}^{(N)},C_{\ell r}^{(N)} \right).
\]
We claim that $\textrm{Cov} \left( C_{ij}^{(N)},C_{\ell r}^{(N)} \right)=0$ unless $\{i,j\}=\{\ell,r\}$. Indeed, if the unordered pairs $\{i,j\}$ and $\{\ell,r\}$ are disjoint, then the two indicators depend on disjoint sets of independent random variables and are therefore independent. 
Suppose now without loss of generality that $i = \ell$ and $j \neq r$. In this case we get
\begin{align*}
\mathbb{P}(C_{ij}^{(N)} = 1, C_{ir}^{(N)} = 1) & = \int_{[0,1)^k} \mathbb{P}(\norm{Y_j - y}_{\infty} < a_N, \norm{Y_r - y}_{\infty} < a_N)   \,dy
\\
& =  \int_{[0,1)^k} \underbrace{\mathbb{P}(\norm{Y_j - y }_{\infty}< a_N)}_{ = (2a_N)^k} \cdot \underbrace{ \mathbb{P}( \norm{Y_r - y}_{\infty} < a_N )}_{= (2a_N)^k} dy
\\
& = (2a_N)^{2k} = \mathbb{P}(C_{ij}^{(N)} = 1) \cdot \mathbb{P}(C_{ir}^{(N)} = 1).
\end{align*}
As both random variables under consideration take on only two different values, the above calculation already establishes their independence. Thus only the cases $(\ell,r)=(i,j)$ and $(\ell,r)=(j,i)$  contribute to the variance of $R_N^{(d)}(s)$. Due to symmetry  we obtain
\[
\textrm{Var}\left(R_N^{(d)}(s)\right) = \frac{4}{N^2} \sum_{\substack{1\leq i <j\leq N\\ i\neq j}} B_{ij}^{(N)} \textrm{Var}\left(C_{ij}^{(N)}\right).
\]
Since $C_{ij}^{(N)}$ is an indicator function, $\textrm{Var}\left(C_{ij}^{(N)}\right) \leq \Exp{C_{ij}^{(N)}} = (2a_N)^k$, implying that
\[
\textrm{Var}\left(R_N^{(d)}(s)\right) \leq \frac{4}{N^2} K_N^{(m)}(s) (2a_N)^k.
\]
By \eqref{eq:KNms} there exists a constant $C_s >0$ not depending on $N$ such that
\[
\textrm{Var}\left(R_N^{(d)}(s)\right) \leq C_s \frac1{N^2} N^2N^{-m/d}N^{-k/d}= O_s\left(\frac1N\right).
\]
Now, the almost sure convergence follows from Lemma \ref{lem:as_convergence}. 
\end{proof}

It is now immediate to show for low-discrepancy sequences, i.e. sequences which fulfill $D_N((x_n)_{n \geq 1}) = O(\log(N)^d/N)$, that the function $K_N^{(m)}(s)$ satisfies the assumptions from Theorem~\ref{thm:mixed}. Thereby it allows to identify low-discrepancy sequences as concrete examples for the deterministic part of the $d$-dimensional mixed sequence. Moreover, note that it suffices to only have one stochastic coordinate while $d-1$ of the dimensions may be entirely deterministic. This allows a heuristic interpretation that low-discrepancy sequences are not far off from also having Poissonian pair correlation. This interpretation is consistent with the existence of sequences having both properties simultaneously which has recently been proven in \cite{Por26}.
\begin{proof}[Proof of Corollary~\ref{cor:low-discrepancy}]
In the case $m = 0$ we are dealing with a sequence of i.i.d. random variables distributed uniformly on $[0,1)^d$ and we can directly apply Theorem 1 from \cite{HKL19}. So let $m \geq 1$.
By Theorem~\ref{thm:mixed}, it suffices to prove \eqref{eq:KNms}. Fix an $s > 0$, let $a_N:=\frac{s}{N^{1/d}}$ and choose $N$ large enough such that $a_N \leq \frac{1}{2}$. For $x\in [0,1)^m$ define 
\[
Q(x,a_N) := \left\{ y\in [0,1)^m : \norm{y-x}_\infty\leq a_N \right\}.
\]
with Lebesgue measure 
$\lambda_m(Q(x,a_N))=(2a_N)^m$. Since $Q(x,a_N)$ is the union of at most $2^m$ axis-parallel boxes, the discrepancy estimate can be applied to each box separately.
Therefore, by the definition of the discrepancy, we obtain uniformly in $x$ the equality
\[ 
\#\left\{ 1\leq j\leq N: x_j\in Q(x,a_N) \right\} = N(2a_N)^m + O_{m,s}\left(ND_N((x_n)_{n \geq 1})\right).
\]
and hence
\[
\#\left\{ 1\leq i,j\leq N: \norm{x_i-x_j}_\infty\leq a_N \right\} = N^2(2a_N)^m + O_{m,s}\left(N^2D_N((x_n)_{n \geq 1})\right).
\]
Removing the diagonal terms $i=j$ yields
\[
K_N^{(m)}(s) = N^2(2a_N)^m + O_{m,s}\left(N^2D_N((x_n)_{n \geq 1})\right) - N.
\]
By \eqref{eq:discrepancy} and $m<d$, we have
\[
D_N((x_n)_{n \geq 1}) =O\left(\frac{\log(N)^m}{N}\right) =o(a_N^m).
\]
Since $m<d$, we also have $N=o(N^2a_N^m)$. Hence
\[
K_N^{(m)}(s) = N^2(2a_N)^m + o(N^2a_N^m), 
\]
as claimed. This completes the proof.
\end{proof}

\section{Multidimensional Schatte's Theorem} \label{sec:Schatte}
In this section we prove Theorem~\ref{thm:schatte_multidimensional}. Apart from being of independent interest, it will be also used later on to deduce Corollary \ref{cor:RWDensity} from Theorem \ref{thm:randomwalk}. A central step in our proof of Theorem~\ref{thm:schatte_multidimensional} is to apply the Erd\H{o}s--Tur\'an inequality (see, e.g., \cite[Theorem~1.21]{DT97}) which leads to a significant simplification of the proof, also in the one-dimensional case, in comparison with \cite{schatte:asym_distr_sum}.
\begin{proof}[Proof of Theorem~\ref{thm:schatte_multidimensional}]
(i) Let $f\in L^1([0,1)^d)$ denote the Lebesgue density of $Y$. Then
\[
c_r=\int_{[0,1)^d}e^{2\pi i\langle r,x\rangle}f(x) \mathrm{d}x, \qquad r\in\mathbb Z^d.
\]
By the Riemann--Lebesgue lemma, $\lim_{|r| \to \infty} c_r = 0$, 
where for a vector $v\in \R^d$ we denote its $\ell^1$-norm by $|v|:= |v_1| + \cdots + |v_d|$, and the convergence holds for any sequence of vectors whose $\ell^1$-norm goes to $\infty$. Hence, there exists an $R>0$ such that $|c_r|<\frac{1}{2}$ for $|r|>R$. Now fix $r\neq 0$. Since
\[
\left|e^{2\pi i\langle r,x\rangle}\right|=1,
\]
we have
\[
|c_r| = \left| \int_{[0,1)^d}e^{2\pi i\langle r,x\rangle}f(x) \mathrm{d}x \right| \leq \int_{[0,1)^d}f(x)\mathrm{d}x = 1.
\]
Suppose that $|c_r|=1$. Equality in the triangle inequality implies that there exists $\theta\in\mathbb R$ such that
\[
e^{2\pi i\langle r,x\rangle}=e^{i\theta}
\]
for Lebesgue almost every $x$ satisfying $f(x)>0$. Since $f$ is a density,
\[
A:=\{x\in[0,1)^d:f(x)>0\}
\]
has positive Lebesgue measure. On the other hand,
\[
\{x\in[0,1)^d:e^{2\pi i\langle r,x\rangle}=e^{i\theta}\}
=
\bigcup_{k\in\mathbb Z}
\{x:\langle r,x\rangle=\tfrac{\theta}{2\pi}+k\},
\]
is a countable union of affine hyperplanes, and therefore has Lebesgue measure zero because $r\neq 0$. Since $A$ has positive Lebesgue measure, this is a contradiction. Hence,
\[
|c_r|<1
\]
for every $r\neq0$. Finally, there are only finitely many nonzero $r\in\mathbb Z^d$ with $|r|\leq R$. Therefore,
\[
\sup_{r\neq0}|c_r| = \max\left\{ \max_{0<|r|\leq R}|c_r|, \sup_{|r|>R}|c_r| \right\} < 1,
\]
which completes the proof of (i).\\[12pt]
(ii) Let $\mu_n$ denote the distribution of
\[
S_n=\{Y_1+\cdots+Y_n\}.
\] 
Note that due to the independence of the random variables $Y_i$, $i=1,2,\ldots$, we have that $\mu_n$ is the $n$-fold convolution product of $\mu$, i.e. $\mu_n = \mu^{*n}$. This implies that for each $r\in \Z^d$ the Fourier coefficient $\widehat{\mu_n}(r)$ of $\mu_n$ is given by $c_r^n$.
The multidimensional Erd\H{o}s--Tur\'an inequality (see Remark~\ref{rem:ETK}) yields
\[
\sup_{x\in[0,1)^d} \left| G_n(x)-\prod_{i=1}^d x_i \right| \leq C_d\left(
\frac1H+ \sum_{0<|r|_\infty\leq H} \frac{|c_r|^n} {\prod_{j=1}^d\max\{1,|r_j|\}} \right)
\]
for every positive integer $H$, where $C_d$ depends only on the dimension and $|r|_\infty:=\max_{1\leq j\leq d}|r_j|$. Since
\[
\eta:=\sup_{r \in \mathbb{Z}^d \setminus \{0\}}|c_r|<1,
\]
we obtain
\[
\sup_{x\in[0,1)^d} \left| G_n(x)-\prod_{i=1}^d x_i \right| \leq C_d\left( \frac{1}{H}+ \eta^n \sum_{0<|r|_\infty\leq H} \frac{1}{\prod_{j=1}^d\max\{1,|r_j|\}}
\right).
\]
Now
\[
\sum_{0<|r|_\infty\leq H} \frac1{\prod_{j=1}^d\max\{1,|r_j|\}} = O((1+\log H)^d),
\]
so that
\[
\sup_{x\in[0,1)^d} \left| G_n(x)-\prod_{i=1}^d x_i \right| \leq C_d\left( \frac{1}{H}+\eta^n(1+\log H)^d \right). 
\]
Choose
\[
H:=\left\lfloor\left(\frac{2}{1+\eta}\right)^n\right\rfloor.
\]
so that
\[
\eta^n(1+\log H)^d
=
O(n^d\eta^n).
\]
Since for every $\omega$ satisfying $\max\{\eta, \frac{1+\eta}{2} \}  = \frac{1+\eta}{2} < \omega<1$ we have
\[
\frac{1}{H} =O(\omega^n)
\hspace{3ex}\text{and}\hspace{3ex}
n^d\eta^n=O(\omega^n),
\]
it follows that there exist constants $C>0$ and $\omega<1$ such that
\[
\sup_{x\in[0,1)^d} \left| G_n(x)-\prod_{i=1}^d x_i \right| \leq C\omega^n,
\]
This completes the proof.\\[12pt]
\end{proof}

\begin{remark}\label{rem:ETK}
The Erd\H{o}s--Tur\'an--Koksma inequality \cite[Theorem~1.21]{DT97} is stated for finite point sets, whereas we applied it to the probability measure $\mu_n$. This is justified, since the inequality holds for every Borel probability measure $\nu$ on $\mathbb{T}^d$: apply it to the empirical measure of $M$ i.i.d.\ samples from $\nu$ and let $M\to\infty$. The left-hand side converges almost surely by the Glivenko--Cantelli theorem, and each of the finitely many Fourier coefficients on the right-hand side converges almost surely by the strong law of large numbers.
\end{remark}

\begin{remark}\label{Rem:GenSchatte}
The following generalization of Theorem~\ref{thm:schatte_multidimensional}(i) holds: 
Let $Y$ be a random variable on $[0,1)^d$, and let $\mu$ be the  distribution of $Y$.
Consider the Lebesgue-decomposition 
\[
\mu = \eta + \rho
\] 
of $\mu$, where the measure $\eta$ 
is absolutely continuous and the  measure $\rho$ is singular with respect to the $d$-dimensional Lebesgue-measure $\lambda_d$ restricted 
to $[0,1)^d$ (see, e.g., \cite[Chapter~VII, \S~2]{Elstrodt}). Due to the Radon-Nikodym theorem, $\eta$ has 
a density $f\in L^1([0,1)^d)$. If 
\[
\lambda_d(\{ f>0\}) > 0,
\]
then the Fourier coefficients $(c_r)_{r\in \Z^d}$ of $Y$ satisfy
\[
\sup_{r\in \Z^d\setminus \{0\}} |c_r| < 1.
\]
Indeed, we may adapt the proof approach of Theorem~\ref{thm:schatte_multidimensional}(i): Due to $\lambda_d(\{ f>0\}) > 0$,  we get
\[
1 = \mu([0,1)^d) = \eta([0,1)^d) + \rho([0,1)^d) = \int_{[0,1)^d} f(x)\, dx + \rho([0,1)^d) > \rho([0,1)^d) =:\overline{\rho}.
\]
Hence we get for $r\in \Z^d$ that
\begin{equation}\label{est:crintfrho}
|c_r| 
\le \left| \int_{[0,1)^d} e^{2\pi i \langle r, x \rangle} f(x)\, dx \right| 
+ \left| \int_{[0,1)^d} e^{2\pi i \langle r, x \rangle} \, d\rho(x)\right| 
\le \int_{[0,1)^d} f(x)\, dx + \overline{\rho} =1.
\end{equation}
Due to the Riemann-Lebesgue lemma there exists an $R>0$ such that for all $r$ with $|r| > R$ we get
\begin{equation*}
\left| \int_{[0,1)^d} e^{2\pi i \langle r, x \rangle} f(x)\, dx \right| \le \frac{1-\overline{\rho}}{2}.
\end{equation*}
Fix $r\in \Z^d\setminus \{0\}$. Suppose that $|c_r| = 1$. Then, due to \eqref{est:crintfrho}, we necessarily have 
\[
\left| \int_{[0,1)^d} e^{2\pi i \langle r, x \rangle} f(x)\, dx \right| = \int_{[0,1)^d} f(x)\, dx.
\]
Now we may follow the rest of the proof of Theorem~\ref{thm:schatte_multidimensional}(i) verbatim, 
starting with ``there exists $\theta \in \R$...''.
\end{remark}

\section{Poissonian Pair Correlation for Random Walks}\label{sec:PPCRW}
This section is devoted to proving Theorem \ref{thm:randomwalk} and deriving from it Corollary \ref{cor:RWDensity} by making use of Lemma~\ref{lem:PPCCriterion}.

We are considering a random walk $(X_n)_{n \geq 1}$ on $\mathbb{T}^d$ with arbitrary initial distribution and i.i.d. increments $(Y_n)_{n \geq 1}$. Lemma \ref{lem:mean} will provide the required convergence for the expected value and Lemma~\ref{lem:variance2} the bound on the variance of the random walk pair correlation statistic.

For $s > 0$ let $Q_{N}(s) = Q(0, s/N^{1/d}) = \prod_{j = 1}^d\left[-\frac{s}{N^{1/d}} , \frac{s}{N^{1/d}}\right]\subset \mathbb{T}^d.$
For $1 \leq i < j \leq N$ denote $I=[i,j)\cap\mathbb Z$  and set
\[
Z_I(s)=1_{\left\{  \left\{\sum_{t\in I}Y_t\right\}\in Q_N(s)\right\}}.
\]
Denoting by
\[
\mathcal{I}_N :=\left\{[i,j)\cap\mathbb Z:1\leq i<j\leq N\right\}.
\]
the set of all admissible index intervals we get
\begin{equation}\label{eq:FromRtoZ}
 R_N^{(d)}(s)=\frac2N\sum_{I \in \mathcal{I}_N} Z_I(s). 
\end{equation}
 Throughout the following proofs we fix an $s > 0$ and suppress the dependence on $s$ in most places in the notation, writing thus e.g. $Z_I, Q_N$.

\begin{lemma}\label{lem:mean}
Consider a random walk $(X_n)_{n \geq 1}$ as in Theorem \ref{thm:randomwalk}.
Then for each fixed $s\geq 0$ we have $\lim_{N \rightarrow \infty} \mathbb{E}(R_N^{(d)}(s))=(2s)^d$.
\end{lemma}
\begin{proof}
Let $u_N=\lambda_d(Q_N)=(2s)^d/N$.Note that 
\begin{equation*}
\mathbb{E}(Z_I) = \mathbb{P}\left(\left\{\sum_{i \in I} Y_i \right\} \in Q_N\right) = \mu^{*|I|}(Q_N).
\end{equation*}
In $\mathcal{I}_N$ there are exactly $N-h$ intervals of length $h$, so that using \eqref{eq:FromRtoZ} we obtain
\begin{equation}\label{eq:ExpMid}
\mathbb{E}(R_N^{(d)}(s))=\frac2N\sum_{h=1}^{N-1}(N-h)\mu^{*h}(Q_N)
=(N-1)u_N+2\sum_{h=1}^{N-1}\left(1-\frac hN\right)(\mu^{*h}(Q_N)-u_N),
\end{equation}
where in the second equality we used $2\sum_{h = 1}^{N-1}(1 - h/N) = N-1$.
We claim that the second  summand in (\ref{eq:ExpMid}) is negligible. 
Indeed, on the one hand we have $\lim_{N \to \infty} \mu^{*h}(Q_N) = 0$, where we used $\mu^{*h}(\{0\}) = 0$, and clearly $u_N\to0$. Furthermore, since we assumed that $(\mu^{*h})_{h \geq 1}$ converges geometrically fast to the Lebesgue measure, for  appropriate $C > 0$ and $\omega \in (0,1)$ we obtain
\begin{equation*}
|\mu^{*h}(Q_N) - u_N| \leq C\omega^h.
\end{equation*}
Dominated convergence gives thus
\begin{equation*}
\lim_{N \rightarrow \infty} 2\sum_{h=1}^{N-1}\left(1-\frac hN\right)(\mu^{*h}(Q_N)-u_N) = 0, 
\end{equation*}
which finishes the proof.
\end{proof}

Our next aim is to upper-bound the variance of $R_N^{(d)}(s)$. To do so, we first show how to control the covariances of the summands $(Z_I)_{I \in \mathcal{I}_{N}}$ constituting $R_N^{(d)}(s)$.

\begin{lemma}\label{lem:cov2}
Let $(X_n)_{n \geq 1}$ be as in Theorem \ref{thm:randomwalk}, and $\mathcal{I}_N, Z_I$ be as introduced at the beginning of this section. 
For two distinct non-empty index intervals $I,J \in \mathcal{I}_N$, let $a=|I\setminus J|$, $b=|J\setminus I|$. Then
\begin{equation}\label{eq:cov}
 |\operatorname{Cov}(Z_I,Z_J)|\le C\omega^{\max\{a,b\}},
\end{equation}
where $C$ and $\omega$ are as in Theorem~\ref{thm:randomwalk}.
If $I\cap J=\emptyset$, then $\Cov(Z_I,Z_J) = 0$.
\end{lemma}
\begin{proof}
Fix $I,J \in \mathcal{I}_N$ and 
suppose $a\ge1$.
Let $\mathcal{F} = \mathcal{F}_{I,J} = \sigma(Y_i: i \notin I \setminus J)$.
Thus conditioning on $\mathcal{F}$ leaves only the private increments in $I$, i.e. $\sum_{i \in I \setminus J} Y_i$, random. More precisely, with $W:=\sum_{t\in I\cap J}Y_t$ we have $\mathbb{E}[Z_I|\mathcal{F}]=\mu^{*a}(Q_N-W)$, and $Q_N-W$ is a translate of $Q_N$.
By our assumption that $(\mu^{*h})_{h \geq 1}$ converges geometrically fast to the Lebesgue measure, for some $C > 0$ and $\omega \in (0,1)$ and any translate $Q$ of $Q_N$ in $\mathbb{T}^d$ it holds that
\begin{equation}\label{eq:MidRes2}
|\mu^{*a}(Q) - u_N| \leq C\omega^a.
\end{equation}
To upper-bound $\Cov(Z_I, Z_J)$ we will use the facts that $Z_J$ is $\mathcal{F}$-measurable and that it takes values between $0$ and $1$.
We have
\begin{align*}
|\Cov(Z_I,Z_J)| & = |\mathbb{E}[Z_I(Z_J - \mathbb{E}(Z_J))]| 
= |\mathbb{E}[\mathbb{E}[Z_I(Z_J - \mathbb{E}(Z_J))|\mathcal{F}]]| 
\\
&\stackrel{Z_J \text{ is } \mathcal{F}-\text{measurable}}{=} |\mathbb{E}[(Z_J - \mathbb{E}(Z_J)) \mathbb{E}[Z_I|\mathcal{F}]]| = |\mathbb{E}[(Z_J - \mathbb{E}(Z_J)) (\mathbb{E}[Z_I|\mathcal{F}]-u_N)]|
\\
& \leq C\omega^a \, \mathbb{E}|Z_J - \mathbb{E}(Z_J)| \leq C\omega^a.
\end{align*}
Switching the roles of $I$ and $J$ provides the complementary bound with the exponent $b$. Finally, if $I\cap J=\emptyset$, then $Z_I$ and $Z_J$ are
independent, and therefore $\Cov(Z_I,Z_J)=0$.
\end{proof}

This allows us to prove the desired bound on the variance.

\begin{lemma}\label{lem:variance2}
Let $(X_n)_{n \geq 1}$ be as in Theorem \ref{thm:randomwalk}.
For fixed $s\geq 0$ we have $\var(R_N^{(d)}(s))=O_s(\log(N)^3/N)$.
\end{lemma}
\begin{proof}
 Let $\mathcal{I}_N, Z_I$ be as at the beginning of this section.
Let $\omega$ be as in Theorem \ref{thm:randomwalk}. Our aim is to find an upper-bound on
\begin{equation*}
\var(R_N^{(d)}(s)) = \frac{4}{N^2} \var\left( \sum_{I \in \mathcal{I}_N} Z_I(s) \right) = \frac{4}{N^2} \sum_{I,J \in \mathcal{I}_N}\Cov\left( Z_I, Z_J   \right)
\end{equation*}
We decompose $\mathcal{I}_{N} \times \mathcal{I}_{N}$ into $5$ subsets
\begin{equation}\label{eq:IUnion}
\mathcal{I}_{N} \times \mathcal{I}_N = \bigcup_{i = 1}^5 \mathcal{I}_N^{(i)},
\end{equation}
with $\mathcal{I}_N^{(i)}$ to be defined in the sequel and consider the contributions of increments corresponding to each $\mathcal{I}_N^{(i)}$ separately. 
Choose $L=\lceil A\log N\rceil$, with $A = A(\omega)$ so large that $\omega^L\le N^{-5}$. Now we define and analyze the five subsets of indices.

Let
\begin{equation*}
\mathcal{I}_N^{(1)} = \{ (I,J) \in \mathcal{I}_N \times \mathcal{I}_N : |I \cap J|> 0 \text{ and } \max\{ |I \setminus J|, |J \setminus I| \} \geq L  \}.
\end{equation*}
Clearly, $|\mathcal{I}_N^{(1)}| \leq N^4$. Moreover, by Lemma \ref{lem:cov2} for each $(I,J) \in \mathcal{I}_N^{(1)}$ we have
\begin{equation*}
|\Cov(Z_I,Z_J)| \leq C \omega^{L} \leq \frac{C}{N^5}.
\end{equation*}
Thus altogether
\begin{equation}\label{eq:I1}
\sum_{(I,J) \in \mathcal{I}_N^{(1)}} |\Cov(Z_I, Z_J)|\leq N^4 \frac{C}{N^5} = \frac{C}{N}.
\end{equation}
Now let
\begin{equation*}
\mathcal{I}_N^{(2)} = \{(I,J) \in \mathcal{I}_N \times \mathcal{I}_N: |I \cap J| > 0  \text{ and } \max\{ |I \setminus J|, |J \setminus I| \} < L \text{ and } |I| < 2L\},
\end{equation*}
so that $\mathcal{I}_N^{(2)}$ consists of interval pairs with small private parts, such that the interval $I$ is short. We first estimate the size of $|\mathcal{I}_N^{(2)}|$. There are at most $N$ possibilities to choose the left end point of $I$ and $2L$ for its right endpoint. That makes at most $2NL$ choices $I$. Once the interval $I$ is chosen, there are at most $4L^2$ ways to choose $J$, because both private parts have size at most $L$. Altogether we get $|\mathcal{I}^{(2)}_N| \leq 8NL^3$. For $(I,J) \in \mathcal{I}_N^{(2)}$ we  use the trivial upper bound $|\Cov(Z_I,Z_J)| \leq 1 $ and obtain
\begin{equation}\label{eq:I2}
\sum_{(I,J) \in \mathcal{I}^{(2)}_N} |\Cov(Z_I,Z_J)| \leq 8NL^3.
\end{equation}

Analogously for
\begin{equation*}
\mathcal{I}_N^{(3)} = \{(I,J) \in \mathcal{I}_N \times \mathcal{I}_N: |I \cap J| > 0 \text{ and } \max\{ |I \setminus J|, |J \setminus I| \} < L \text{ and } |J| < 2L\},
\end{equation*}
we obtain
\begin{equation}\label{eq:I3}
\sum_{(I,J) \in \mathcal{I}^{(3)}_N} |\Cov(Z_I,Z_J)| \leq 8NL^3.
\end{equation}
Next, we consider
\begin{equation*}
\mathcal{I}_N^{(4)} = \{ (I,J) \in \mathcal{I}_N \times \mathcal{I}_N : |I \cap J| > 0 \text{ and }  \max\{ |I \setminus J|, |J \setminus I| \} < L \text{ and } \min\{|I|, |J|\} \geq 2L \}.
\end{equation*}
Trivially, there are at most $N^2$ choices for $I$. Fix such an interval
$I=[i,j)\cap\mathbb Z$, and write $J=[k,\ell)\cap\mathbb Z$. Since $I$ and $J$ overlap, the difference between their left endpoints is contained in one of the private parts $I\setminus J$ or $J\setminus I$. Thus there are at most $2L$ possible integer values for $k$ and at most $2L$ for $\ell$, giving at most $4L^2$ choices for $J$ once $I$ is fixed. Consequently, $
|\mathcal I_N^{(4)}|\leq N^2\cdot 4L^2=4N^2L^2.$ The assumption on the geometric convergence of $(\mu^{*h})_{h \geq 1}$ to the Lebesgue measure yields for any $I$ with $|I| \geq 2L$ that
\begin{equation*}
|\mathbb{E}(Z_I) - u_N| \leq C\omega^{2L} \leq \frac{C}{N^{10}}.
\end{equation*}
Since $u_N = (2s)^d/N$ we thus get that $\mathbb{E}[Z_I]$ is of the order $1/N$. Since $Z_I, Z_J$ are indicator functions we get for some $C_s > 0$
\begin{equation*}
|\Cov(Z_I,Z_J)| \leq 2\mathbb{E}(Z_I) \leq 2\frac{(2s)^d}{N} + \frac{C}{N^{10}}\leq \frac{C_s}{N}, \qquad (I,J) \in \mathcal{I}_N^{(4)}.
\end{equation*}
Summing up and applying the bound on the number of terms in the sum yields
\begin{equation}\label{eq:I4}
\sum_{(I,J) \in \mathcal{I}_N^{(4)}}  |\Cov(Z_I,Z_J)| \leq 4C_sNL^2. 
\end{equation}
Finally, we come to the pairs of non-overlapping intervals.
\begin{equation}
\mathcal{I}_N^{(5)} = \{ (I,J) \in \mathcal{I}_N \times \mathcal{I}_N : |I \cap J| = 0\}.
\end{equation}
Due to the independence of $Z_I, Z_J$ for $(I,J) \in \mathcal{I}_N^{(5)}$ we immediately get $\Cov(Z_I, Z_J) = 0.$
Altogether, (\ref{eq:I1}),(\ref{eq:I2}), (\ref{eq:I3}) and (\ref{eq:I4}) yield
\begin{equation*}
\var(R_N^{(d)}(s)) \leq \frac{4}{N^2} \sum_{i = 1}^5 \sum_{(I,J) \in \mathcal{I}_N^{(i)}} |\Cov(Z_I,Z_J)| \leq \frac{4}{N^2}\left( \frac{C}{N} + 16NL^3 + 4C_sNL^2 \right) \leq \widetilde{C}\frac{L^3}{N},
\end{equation*}
and since $L$ is proportional to $\log(N)$, this finishes the proof. \end{proof}
Theorem~\ref{thm:randomwalk} follows almost immediately.
\begin{proof}[Proof of Theorem \ref{thm:randomwalk}] Lemma~\ref{lem:mean} provides the required convergence of the expected values and Lemma~\ref{lem:variance2} the upper bound on the variance to apply Lemma~\ref{lem:PPCCriterion} .
\end{proof}

Now we prove that the hypothesis of  Theorem \ref{thm:randomwalk} is in particular satisfied if the increments $(Y_n)_{n \geq 1}$ have Lebesgue density, i.e. we prove Corollary \ref{cor:RWDensity}.
\begin{proof}[Proof of Corollary \ref{cor:RWDensity}]
As the distribution $\mu$ has a Lebsgue density, we obviously have for any $h \geq 1$ that $\mu^{*h}(\{0\}) = 0.$ It is thus enough to show that for some $C > 0$ and $\omega \in (0,1)$ we have $\lVert  \mu^{*h} - \lambda_d\rVert_{TV} \leq C\omega^h$.
Choose $0<M<\infty$ and put $u = \min\{f,M\}$. The integral $a=\int u\,d\lambda_d$ is positive. Put $g=u/a$. Then $g$ is a bounded probability density and $f\ge ag$. So for any measurable $A \subset \mathbb{T}^d$ one has
$\mu^{*n}(A)\ge a^n(g\lambda_d)^{*n}(A)$.
Theorem~\ref{thm:schatte_multidimensional} gives 
$q:=\sup_{k\ne0}|\widehat g(k)|<1$. Since $g\in L^2$, Parseval's identity yields $\sum_{k \in \mathbb{Z}^d}|\widehat g(k)|^2<\infty$. Thus
\[
\lim_{n \rightarrow \infty}\sum_{k\in \mathbb{Z}^d \setminus \{0\}}|\widehat g(k)|^n\le
\lim_{n \rightarrow \infty}q^{n-2}\sum_{k\in \mathbb{Z}^d \setminus\{0\}}|\widehat g(k)|^2 = 0.
\]
The absolutely convergent Fourier series of $g^{*n}$ for $n \geq 2$ represents a continuous version of that density, and, since $\widehat{g}(0)=1$, its distance from $1$ in supremum norm tends to zero. Thus, for some $m$ it holds that $g^{*m}\geq 1/2$ almost everywhere and therefore $f^{*m}\ge a^m/2=:\beta$. Since $f^{*m}\geq\beta$ almost everywhere and $\beta\le 1/2$,
there exists a probability measure $\nu$ such that
\[
\mu^{*m}=\beta\lambda_d+(1-\beta)\nu.
\]
This is the key ingredient to argue that for large $h$, the $h$-step distribution $\mu^{*h}$ is close to the Lebesgue measure. To this end write $h = tm + k,$ where $0 \leq k < m$.
Using $\lambda_d*\sigma=\lambda_d$ for any probability measure $\sigma$ we get
\begin{align*}
\|\mu^{*h}-\lambda_d\|_{\textrm{TV}}
& = \lVert \mu^{*tm + k} - \lambda_d\rVert_{TV}
\\
& = \lVert ( [1-(1-\beta)^t ]\lambda_d + (1-\beta)^t\nu^{*t})*\mu^{*k} - \lambda_d  \rVert_{TV} 
\\
&= \lVert (1-\beta)^t\nu^{*t}*\mu^{*k} - (1-\beta)^t \lambda_d  \rVert_{TV}
\\
& \le(1-\beta)^{t} \le (1-\beta)^{-1}\big((1-\beta)^{1/m}\big)^{h},
\end{align*}
since $t\geq h/m-1$. This is assumption (2) of Theorem~\ref{thm:randomwalk} with $C=(1-\beta)^{-1}$ and $\omega=(1-\beta)^{1/m}$, which finishes the proof.
\end{proof}

\begin{remark}\label{rem:GeneralMC}
 \begin{enumerate}
 \item We remark that with the help of Theorem \ref{thm:randomwalk} one can show almost sure PPC for random walks with increments which do not have a Lebesgue density. 
 As an example consider
 \begin{equation*}
   \mu = \frac{1}{2}\lambda_d + \frac{1}{2}\delta_{(\sqrt{\frac{1}{2}}, \ldots, \sqrt{{\frac{1}{2}}})}.
 \end{equation*}
 Indeed, with $v:=(\sqrt{1/2},\ldots,\sqrt{1/2})$ we have $\mu^{*h}=(1-2^{-h})\lambda_d+2^{-h}\delta_{hv}$. Hence $\|\mu^{*h}-\lambda_d\|_{TV}\le 2^{-h}$, and $\mu^{*h}(\{0\})=0$ since $h\sqrt{1/2}\notin\Z$.
 \item It is easy to modify the proof of Theorem \ref{thm:randomwalk} to see the following: If we drop the assumption $\mu^{*h}(\{0\}) = 0, h \geq 1$, then we almost surely obtain
 \begin{equation*}
\lim_{N \rightarrow \infty} R_N^{(d)}(s) = (2s)^d + 2\sum_{h = 1}^{\infty} \mu^{*h}(\{0\}).
 \end{equation*}
 The series converges, since $\mu^{*h}(\{0\})\le\|\mu^{*h}-\lambda_d\|_{TV}\le C\omega^h$. For example, $\mu=\frac12\lambda_d+\frac12\delta_{(1/2,\ldots,1/2)}$ gives the limit $(2s)^d+\frac{2}{3}$.
 \end{enumerate}
\end{remark}

{\bf Acknowledgments.}  Mario Ullrich's research was funded in whole or in part by the Austrian Science Fund (FWF) [10.55776/PAT3265626]. Marcin Wnuk gratefully acknowledges the support of the DFG within project~522337282. For open access purposes, the authors have applied a CC BY public copyright license to any author accepted manuscript version arising from this submission.

    {\bf AI usage disclaimer.} In the course of preparing this paper, the authors made use of AI for discussion of proof strategies, and language refinement. The authors subsequently verified all claims, supplied missing details, and corrected inaccuracies. No AI-generated text or argument was included without critical review. The authors assume full responsibility for the accuracy and originality of the final manuscript.

\bibliographystyle{alpha}
\bibdata{literatur}
\bibliography{literatur}

\end{document}